\pdfoutput=1
\documentclass[a4paper]{amsart}

\usepackage{amsthm}
\usepackage{amssymb}
\usepackage{dsfont}
\usepackage{enumitem}
\usepackage{stmaryrd}
\usepackage[mathcal]{euscript}
\usepackage{tikz-cd} 
\usepackage{microtype}
\usepackage{mathtools}

\usepackage[top=33mm, bottom=33mm, outer=30mm, inner=30mm, marginparwidth=20mm]{geometry}

\numberwithin{equation}{section}

\usepackage{hyperref}
\hypersetup{%
  bookmarksnumbered=true,%
  colorlinks=true,%
  linkcolor=[RGB]{0, 0, 153},
  citecolor=[RGB]{0,153,51},      
  urlcolor=[RGB]{153,0,0},
  filecolor=blue,%
  menucolor=blue,%
  bookmarksopen=true,%
  bookmarksdepth=2,%
  pageanchor=true,
  breaklinks=true,
  pdfusetitle=true}

\usepackage[nameinlink,capitalize]{cleveref}

\usepackage[
sorting=nyt,
backend=bibtex,
style=alphabetic,
url=false,
doi=false,
isbn=false, %
maxnames=50
]{biblatex}
\renewbibmacro{in:}{}
\defbibheading{bibliography}[\refname]{\section*{#1}}
\makeatletter
\@namedef{subjclassname@2020}{\textup{2020} Mathematics Subject Classification}
\makeatother

\theoremstyle{plain}
\newtheorem{thm-intro}{Theorem}
\expandafter\renewcommand\csname thethm-intro\endcsname{\Alph{thm-intro}}
\crefname{thm-intro}{Theorem}{Theorems}

\usepackage{aliascnt}

\newcounter{statement}[section]

\theoremstyle{plain}
\newaliascnt{theorem}{statement}
\newtheorem{theorem}[theorem]{Theorem}
\aliascntresetthe{theorem}

\newaliascnt{proposition}{statement}
\newtheorem{proposition}[proposition]{Proposition}
\aliascntresetthe{proposition}

\newaliascnt{defproposition}{statement}
\newtheorem{defproposition}[defproposition]{Definition-Proposition}
\aliascntresetthe{defproposition}

\newaliascnt{lemma}{statement}
\newtheorem{lemma}[lemma]{Lemma}
\aliascntresetthe{lemma}

\newaliascnt{corollary}{statement}
\newtheorem{corollary}[corollary]{Corollary}
\aliascntresetthe{corollary}

\newaliascnt{conjecture}{statement}

\aliascntresetthe{conjecture}

\theoremstyle{definition}
\newaliascnt{definition}{statement}
\newtheorem{definition}[definition]{Definition}
\aliascntresetthe{definition}

\newaliascnt{example}{statement}

\aliascntresetthe{example}

\newaliascnt{construction}{statement}

\aliascntresetthe{construction}

\newaliascnt{setup}{statement}

\aliascntresetthe{setup}

\newaliascnt{notation}{statement}

\aliascntresetthe{notation}

\newaliascnt{chunk}{statement}

\aliascntresetthe{chunk}

\theoremstyle{remark}
\newaliascnt{remark}{statement}
\newtheorem{remark}[remark]{Remark}
\aliascntresetthe{remark}

\newaliascnt{question}{statement}

\aliascntresetthe{question}

\theoremstyle{remark}
\newtheorem*{ack}{Acknowledgements}
\newtheorem*{AI}{AI disclosure}
\newtheorem*{conventions}{Conventions}

\newtheorem*{orga-proof}{Organization of the paper and strategy of proof}

\crefformat{equation}{(#2#1#3)}
\crefname{theorem}{Theorem}{Theorems}
\crefname{proposition}{Proposition}{Propositions}
\crefname{defproposition}{Definition-Proposition}{Definition-Propositions}
\crefname{lemma}{Lemma}{Lemmas}
\crefname{corollary}{Corollary}{Corollaries}
\crefname{conjecture}{Conjecture}{Conjectures}
\crefname{definition}{Definition}{Definitions}
\crefname{example}{Example}{Examples}
\crefname{construction}{Construction}{Constructions}
\crefname{setup}{Setup}{Setups}
\crefname{notation}{Notation}{Notations}
\crefname{remark}{Remark}{Remarks}
\crefname{question}{Question}{Questions}

\DeclareMathOperator{\Spec}{Spec}

\DeclareMathOperator{\Tr}{Tr}

\DeclareMathOperator{\Hom}{Hom}

\newcommand{\Aut}{\operatorname{Aut}}

\renewcommand{\dim}{\operatorname{dim}}

\newcommand{\id}{\mathrm{id}}

\newcommand{\Pic}{\operatorname{Pic}}

\newcommand{\reg}{\operatorname{reg}}

\newcommand{\mcE}{\mathcal{E}}
\newcommand{\mcF}{\mathcal{F}}

\newcommand{\sfM}{\mathsf M}

\newcommand{\fm}{\mathfrak{m}}

\newcommand{\cO}{\mathcal{O}}

\newcommand{\cM}{\mathcal{M}}
\newcommand{\cHom}{\mathcal{H}\!om}

\newcommand{\Qcoh}{\operatorname{QCoh}}

\newcommand{\isom}{\cong}
\newcommand{\BG}{\mathrm{B}}      %

\renewcommand{\le}{\leqslant}
\renewcommand{\ge}{\geqslant}

\iffalse

\newcommand{\Charles}[1]{}

\else

\newcommand{\marg}[1]{\normalsize{{
			\color{red}\footnote{{\color{blue}#1}}}{\marginpar[\vskip
			-.25cm{\color{red}\hfill\thefootnote$\implies$}]{\vskip
				-.2cm{\color{red}$\impliedby$\tiny\thefootnote}}}}}
\newcommand{\Charles}[1]{\marg{(Charles) #1}}

\fi

\title[Quasi-torsor covers of local splinters are tame]{
	Quasi-torsor covers of local splinters are tame
}

\author[Charles~Vial]{Charles Vial}
\address{Fakult\"at f\"ur Mathematik, Universit\"at Bielefeld, D-33501 Bielefeld, Germany
}
\email{vial@math.uni-bielefeld.de}

\thanks{This research was funded by the Deutsche Forschungsgemeinschaft (DFG, German Research Foundation) -- Project-ID~491392403 -- TRR~358.}


\date{\today}
\begin{document}
\begin{abstract}
	Let $G$ be a finite locally free group scheme over a scheme~$S$, acting on an $S$-scheme~$Y$
with affine quotient map $Y\to X$. We show that the action is tame in the sense of
Chinburg--Erez--Pappas--Taylor and Carvajal-Rojas, i.e.\ has surjective trace locally on~$S$, if
and only if the quotient stack $[Y/G]$ is tame in the sense of Abramovich--Olsson--Vistoli,
i.e.\ pushforward to~$X$ is exact on quasi-coherent sheaves. 
As a
consequence, quasi-torsor covers of schemes whose local rings are splinters have linearly
reductive stabilizers. Together with the local structure of tame stacks over an algebraically
closed field $k$, we answer a question of Carvajal-Rojas by showing that   a strongly $F$-regular henselian local $k$-algebra $R$ with residue
field~$k$ has a strongly $F$-regular finite local extension $R^\star$ such that every
finite torsor over a big open of $\Spec R^\star$ extends to a finite torsor over~$\Spec R^\star$. 
\end{abstract}
\maketitle

\vspace{-10pt}
\section{Introduction}\label{sec:intro}

Let $\Gamma$ be a finite group acting faithfully on a Dedekind ring~$B$, with ring of invariants~$A$.
Classically, the extension $B/A$ is tamely ramified if and only if the trace $B\to A$,
$b\mapsto\sum_{\gamma\in\Gamma}\gamma(b)$, is surjective, if and only if the inertia groups of the
primes of~$B$ have order prime to the residue
characteristics. 
In this note, we start by extending such equivalences to actions of finite group schemes on arbitrary schemes.

Let $G$ be a finite locally free group scheme over a scheme~$S$ acting on an $S$-scheme~$Y$, and
let $\pi\colon Y\to X$ be a $G$-invariant affine morphism of $S$-schemes such that
$\cO_X\to(\pi_*\cO_Y)^G$ is an isomorphism. Locally on~$S$, the action has a \emph{trace}
$\pi_*\cO_Y\to\cO_X$, which is well defined up to a unit. Following
Carvajal-Rojas~\cite[Def.~3.14]{carvajal_rojas_finite_torsors_over_strongly_f_regular_singularities},
the action is said to be \emph{tame} if, locally on~$S$, its trace is surjective\,; see
\cref{def:tame-action}.  
On the other hand, following Abramovich--Olsson--Vistoli, the quotient stack $[Y/G]$ is said to be \emph{tame} if the pushforward
of quasi-coherent sheaves along $[Y/G]\to X$ is
exact~\cite[Def.~3.1]{abramovich_olsson_vistoli_tame_stacks}.

\begin{thm-intro}\label{thm:B}
	Let $S$ be a scheme, let $G$ be a finite locally free $S$-group scheme acting on an
	$S$-scheme~$Y$, and let $\pi\colon Y\to X$ be a $G$-invariant affine morphism of $S$-schemes
	such that $\cO_X\to(\pi_*\cO_Y)^G$ is an isomorphism. The following statements
	are equivalent\,:
	\begin{enumerate}
		\item \label{item:B-stack} the quotient stack $[Y/G]$ is tame in the sense of \cref{def:tame-stack}\,;
		\item \label{item:B-trace} the action of $G$ on $Y$ is tame in the sense of \cref{def:tame-action}\,;
		\item \label{item:B-splitting} $q^\sharp \colon \cO_{[Y/G]} \to q_*\cO_Y$ splits locally on $X$, where $q\colon Y \to [Y/G]$ is the quotient morphism\,;
	\item \label{item:B-lr-stab} the stabilizer $G_y$ is linearly reductive for all $y\in Y$.
\end{enumerate}
\end{thm-intro}

A group
scheme $G$ over~$S$ is \emph{linearly reductive} if the functor $V\mapsto V^G$ on $G$-equivariant
quasi-coherent $\cO_S$-modules is exact~\cite[Def.~2.2]{abramovich_olsson_vistoli_tame_stacks}, in
other words, if the classifying stack $\BG_SG$ is tame. Thus \cref{thm:B} in the special case $Y=S$
is Maschke's theorem over a base~\cite[Lem.~5.1]{vial_fundamental_group_schemes_gFr}.
Under the assumption that $\pi$ is locally of finite presentation, the equivalence
\labelcref{item:B-stack}$\Leftrightarrow$\labelcref{item:B-lr-stab}
is \cite[Thm.~3.2]{abramovich_olsson_vistoli_tame_stacks}\,; our proof of
\labelcref{item:B-lr-stab}$\Rightarrow$\labelcref{item:B-stack} does not use the local structure
theorem of tame stacks~\cite[Prop.~3.6]{abramovich_olsson_vistoli_tame_stacks}.
In the affine case, \labelcref{item:B-splitting} is equivalent to the definition of tameness of
Chinburg--Erez--Pappas--Taylor~\cite[Def.~2.1]{chinburg_erez_pappas_taylor_tame_actions}
by~\cite[Prop.~2.8]{chinburg_erez_pappas_taylor_tame_actions}\,; see
\cref{rmk:total-integral}. 
As such, the equivalence
\labelcref{item:B-trace}$\Leftrightarrow$\labelcref{item:B-splitting} is due to
Cohen--Fischman~\cite[Prop.~1.5(1)]{cohen_fischman_semisimple_extensions}, and the equivalence
\labelcref{item:B-splitting}$\Leftrightarrow$\labelcref{item:B-lr-stab}
answers~\cite[\S4, Question~3]{chinburg_erez_pappas_taylor_tame_actions} for finite locally free
group schemes. 
Moreover, in the affine case, the implication
\labelcref{item:B-splitting}$\Rightarrow$\labelcref{item:B-stack} is~\cite[Lem.~2.3]{chinburg_erez_pappas_taylor_tame_actions}, and Marques proves the converse
when $X$ is Noetherian and $\pi$ is flat~\cite[Thm.~6]{marques_actions_moderees}.
Our main contribution is a proof of \labelcref{item:B-stack}$\Leftrightarrow$\labelcref{item:B-trace}
in general, which we achieve via the construction of an \emph{equivariant trace}\,; see
\S\ref{sec:trace-construction}.

\Cref{thm:B} is the combination of \cref{prop:tame,prop:tame-stabilizers,prop:tame-splitting}. 
The statement and proof of \cref{thm:B} extend to algebraic spaces $X$ and~$Y$, by \'etale localization
on~$X$, provided~\labelcref{item:B-splitting} is read \'etale-locally on~$X$ and~\labelcref{item:B-lr-stab}
for the field-valued points of~$Y$. 
We refer to \Cref{thm:finite-covers} which in fact extends
\cref{thm:B} to finite locally
free covers of algebraic stacks with finite inertia. 
\medskip

Condition~\labelcref{item:B-splitting} is close to the definition of a splinter. Recall that a Noetherian
scheme $X$ is a \emph{splinter} if, for every finite surjective morphism $f\colon Z\to X$, the map
$\cO_X\to f_*\cO_Z$ splits as $\cO_X$-modules.
We say that a locally Noetherian scheme $X$ is a \emph{local splinter} if its local rings are
splinters, or equivalently if $X$ is covered by affine open subschemes that are
splinters~\cite[Lem.~2.3]{datta_tucker_permanence_splinters}. Let~$X$ be an integral normal
locally Noetherian $S$-scheme. A \emph{quasi-torsor cover} of~$X$ under~$G$ is a finite surjective
morphism $\pi\colon Y\to X$ with $\pi_*\cO_Y$ reflexive which is a $G$-torsor over a
\emph{big open} of~$X$, i.e.\ over an open subset whose complement has codimension at
least~$2$\,; see \S\ref{sec:quasitorsors}. The action of~$G$ over this big open extends uniquely
to an action of~$G$ on~$Y$ over~$X$~\cite[Rmk.~3.5]{vial_fundamental_group_schemes_gFr}, and
$\cO_X\to(\pi_*\cO_Y)^G$ is an isomorphism~\cite[Rmk.~3.6]{vial_fundamental_group_schemes_gFr}.
Carvajal-Rojas observed~\cite[Prop.~3.17]{carvajal_rojas_finite_torsors_over_strongly_f_regular_singularities} that quasi-torsor covers of splinters are
tame in the sense of \cref{def:tame-action}\,; see \cref{cor:splinter-trace}.
Together with \cref{thm:B}, this
yields\,:

\begin{thm-intro}\label{thm:A}
	Let $\pi\colon Y\to X$ be a quasi-torsor
	cover under a finite locally free $S$-group scheme~$G$. 
	If $X$ is a connected local splinter,	
	then the stabilizer~$G_y$ is a linearly reductive group scheme  for every
	point $y$ of $Y$.
\end{thm-intro}

Let us mention three consequences.
Let $\pi\colon Y \to X$ be a $G$-invariant morphism as in \cref{thm:A}, or more generally as in \cref{thm:B} with a tame action.
First, if $G$ is a constant group scheme, the stabilizers $G_y$ have order prime
to~$\operatorname{char} \kappa(y)$.
Second, if $G$ has unipotent fibers, the stabilizers are trivial\,; by \cref{lem:torsor-criterion}, it follows that $\pi$ is a $G$-torsor.
This recovers~\cite[Prop.~6.2]{chinburg_erez_pappas_taylor_tame_actions} for finite locally free group schemes\,; see also~\cite[Thm.~4.12]{carvajal_rojas_finite_torsors_over_strongly_f_regular_singularities}.
Third, assume that $G$ is a finite group scheme over an algebraically closed field~$k$ of positive
characteristic that acts on $k[[u_1,\dots,u_d]]$, $d\ge2$, freely outside the closed point
and by fixing the closed point.
If $k[[u_1,\dots,u_d]]^G$ is a splinter then $G$ is
linearly reductive. This
recovers~\cite[Prop.~2.7.3, (3)$\Rightarrow$(1)]{liedtke_martin_matsumoto}.
\medskip

By purity~\cite[Lem.~2]{moret-bailly_purete},
every quasi-torsor cover of a regular scheme $X$ is a finite torsor. 
In general, the failure for quasi-torsor covers to be finite torsors, or equivalently the failure for finite torsors over the regular locus to extend to torsors over $X$,  
 measures how singular~$X$ is.
In characteristic zero, building on the work of Xu~\cite{xu_finite_fundamental_group_klt} on the finiteness of the local \'etale fundamental group of klt singularities, 
Greb--Kebekus--Peternell \cite[Thm.~1.5]{greb_kebekus_peternell_etale_fundamental_groups_of_klt_spaces} showed that any 
klt quasi-projective complex variety $X$ admits a finite, generically Galois, quasi-\'etale cover~$X^\star$ with the property that any quasi-\'etale cover of~$X^\star$ is \'etale.
In positive characteristic, a similar result was proved in \cite{bhatt_carvajal-rojas_graf_schwede_tucker} for
$F$-finite Noetherian integral
strongly $F$-regular schemes.

 Let now $k$ be an
algebraically closed field of characteristic $p>0$, and let $R$ be an $F$-finite strongly
$F$-regular Noetherian strictly henselian local $k$-algebra which is a domain of dimension at
least two with residue field~$k$. Then $R$ is a
splinter~\cite[Thms.~7.11 \&~9.2]{hochster_tight_closure_strongly_f_regular}, and its
$F$-signature satisfies
$0<s(R)\le1$~\cite{aberbach_leuschke_signature}.
Carvajal-Rojas asked whether $R$ has a finite cover by a strongly $F$-regular local ring, given by
a chain of finite quasi-torsor covers, over which all quasi-torsor covers are torsors~\cite[Question~1.1]{carvajal_rojas_finite_torsors_over_strongly_f_regular_singularities}.
The main result of~\cite{carvajal_rojas_finite_torsors_over_strongly_f_regular_singularities}
provides such a cover for the torsors under the finite $k$-group schemes with solvable neutral
component~\cite[Thm.~4.25]{carvajal_rojas_finite_torsors_over_strongly_f_regular_singularities}.
We use \cref{thm:A} and the local structure of tame stacks~\cite{abramovich_olsson_vistoli_tame_stacks} to remove the solvability assumption and answer the question in general\,:

\begin{thm-intro}[see \cref{thm:CR-main}]\label{thm:C}
	Let $k$ be an algebraically closed field of characteristic $p>0$, and let $R$ be an
	$F$-finite strongly $F$-regular Noetherian strictly henselian local $k$-algebra which is a
	domain of dimension at least two with residue field~$k$. Then there is a finite chain
	$$R=R_0\subsetneq R_1\subsetneq\dots\subsetneq R_t=R^{\star},\quad t\ge0,$$
	of finite local extensions of local rings with the following properties\,:
	\begin{enumerate}
		\item \label{item:C-i} each $\Spec R_i\to\Spec R_{i-1}$ is a quasi-torsor cover under
		a finite $k$-group scheme~$G_i$ which fixes the closed point of~$\Spec R_i$, i.e.\ whose
		stabilizer at this point is~$G_i$\,;
		\item \label{item:C-ii} every torsor over a big open of
		$X^{\star}\coloneqq\Spec R^{\star}$ under a finite $k$-group scheme extends to~$X^{\star}$.
	\end{enumerate}
	Moreover, for every such chain, each $R_i$ is a strongly $F$-regular domain, each $G_i$ is
	linearly reductive, and $|G_1|\cdots|G_t|\le1/s(R)$, where $|G_i|\coloneqq\dim_k\cO(G_i)$ is
	the order of~$G_i$.
\end{thm-intro}

We call such a chain a \emph{maximal cover} of~$R$\,; see \cref{def:maximal-cover-variant}. 
Unlike chains of quasi-\'etale
covers~\cite[Scholium~5.4]{carvajal-rojas_schwede_tucker_fundamental_groups_of_f_regular_singularities_via_f_signature},
a chain of quasi-torsor covers of strongly $F$-regular germs need not eventually consist of
torsors if the groups are not required to fix the closed points.
For instance, the
chain of $\mu_p$-quasi-torsor covers of~\cite[Ex.~7.7]{vial_fundamental_group_schemes_gFr} is
infinite, and infinitely many of its steps are not torsors.
If $R$ is
complete, then \labelcref{item:C-ii} implies that the local Nori fundamental group scheme
of~$X^{\star}$ in the sense of
Esnault--Viehweg~\cite[Def.~2.4]{esnault_viehweg_surface_singularities} is
trivial~\cite[Cor.~3.5.29]{liedtke_martin_matsumoto}.
In dimension two, the strongly $F$-regular complete Noetherian local $k$-algebras with residue
field~$k$ are precisely the linearly reductive quotient
singularities~\cite[Thm.~2.11.5]{liedtke_martin_matsumoto}, that is, the rings
of invariants $k[[u,v]]^G$ of finite linearly reductive $k$-group schemes~$G$ acting on
$k[[u,v]]$ freely outside the closed point and by fixing the closed point. 
For such a ring,
$k[[u,v]]^G\subseteq k[[u,v]]$ is a maximal cover, since torsors over big opens of the regular
scheme $\Spec k[[u,v]]$ extend. In higher dimension, \cref{thm:C} is a substitute for this
description.
\medskip

A consequence of \cref{thm:C} is the following theorem which is an analogue of the extension of flat vector bundles from the regular
locus of a suitable finite cover of a klt
variety~\cite[Thm.~1.14]{greb_kebekus_peternell_etale_fundamental_groups_of_klt_spaces}.
We
say that a vector bundle $\mcE$ on a $k$-scheme~$Z$ is \emph{$F$-trivial} if $(F^{e})^{*}\mcE$ is
trivial for some $e\ge0$, where $F$ denotes the absolute Frobenius of~$Z$.

\begin{thm-intro}\label{thm:F-trivial}
	Let $X^{\star}$ be as in \cref{thm:C}. Every $F$-trivial vector bundle on a big open
	of~$X^{\star}$ is trivial.
\end{thm-intro}

Finally, \cref{thm:B,thm:A} hold over an arbitrary base, in particular in mixed
characteristic. It would be interesting to establish an analogue of \cref{thm:C} in mixed
characteristic, with the perfectoid signature of
Cai--Lee--Ma--Schwede--Tucker~\cite{clmst_perfectoid_signature} in place of the $F$-signature.

\begin{conventions}
For a scheme~$Z$, we write $\cO(Z)\coloneqq\Gamma(Z,\cO_Z)$. An
action of a group scheme~$G$ over a scheme~$S$ on an $S$-scheme~$Y$ is an $S$-morphism
$a\colon Y\times_SG\to Y$, $(y,g)\mapsto yg$, such that $y1=y$ and $(yg)h=y(gh)$. 
A
\emph{torsor} under a finite locally free group scheme is an fppf torsor. A morphism
$\pi\colon Y\to X$ of $S$-schemes is \emph{$G$-invariant} if $\pi\circ a=\pi\circ\mathrm{pr}_1$,
and $(\pi_*\cO_Y)^G$ is the equalizer of
$\pi_*a^{\sharp},\pi_*\mathrm{pr}_1^{\sharp}\colon\pi_*\cO_Y\rightrightarrows
(\pi\circ\mathrm{pr}_1)_*\cO_{Y\times_SG}$.
A \emph{$G$-equivariant} quasi-coherent $\cO_Y$-module is a quasi-coherent module on the groupoid
$Y\times_SG\rightrightarrows Y$ of the
action~\cite[\href{https://stacks.math.columbia.edu/tag/03LI}{Tag~03LI}]{stacks-project}. If
$S=\Spec R$, $Y=\Spec B$ and $G$ are affine, it is a $B$-module~$M$ with a \emph{coaction}
$a_M^{\sharp}\colon M\to M\otimes_R\cO(G)$ which makes $M$ a right $\cO(G)$-comodule and satisfies
$a_M^{\sharp}(bm)=a^{\sharp}(b)\,a_M^{\sharp}(m)$ for $b\in B$ and $m\in M$. Its \emph{invariants}
form the $B^G$-module $M^G\coloneqq\{m\in M\,:\,a_M^{\sharp}(m)=m\otimes1\}$, whose formation
commutes with localization on~$B^G$ since $M^G$ is the kernel of a $B^G$-linear map. We write $\Delta$, $I$ and $\eta\colon R\to\cO(G)$ for the
comultiplication, the antipode and the unit of~$\cO(G)$, and we write $\sigma$ for the map
permuting the two factors of $\cO(G)\otimes_R\cO(G)$.
\end{conventions}

\begin{ack}
	Thanks to Javier Carvajal-Rojas for keeping asking about \cite[Quest.~1.1]{carvajal_rojas_finite_torsors_over_strongly_f_regular_singularities}. 
	His paper \cite{carvajal_rojas_finite_torsors_over_strongly_f_regular_singularities} has been a great source of inspiration over the past few years.
	The idea to consider stacks in order to study quasi-torsor covers of splinters first emerged in 2024 and the construction
	of the equivariant trace of \cref{prop:trace}  was carried out in March 2025 jointly with Johannes Krah whom I thank. 
    Thanks also to the participants of a study group on stacks that I organized in February 2025 in Bielefeld.
\end{ack}

\begin{AI}
In the first version of \cite{vial_fundamental_group_schemes_gFr}, I established the linear reductivity and finiteness of the Nori fundamental group scheme of the regular locus of 
globally $F$-regular projective varieties by a d\'evissage argument using the lifting property of the splinter property along crepant morphisms  established in \cite{krah-vial}. 
Conversations with LLMs in September 2026 suggested an alternative route to linear reductivity via Maschke's theorem. This not only simplified my original approach in \cite{vial_fundamental_group_schemes_gFr} but also initiated the results of this paper. 

LLMs were also used for searching the literature, for the
initial drafting of certain passages, for copy-editing and checking for correctness.
I take full responsibility for the content  of the paper.
\end{AI}

\section{On different notions of tameness}\label{sec:tameness}

Let $S$ be a scheme and let $p\colon G\to S$ be a finite locally free group scheme over $S$ acting on an $S$-scheme $Y$, with action
$a\colon Y\times_SG\to Y$.
Let $\pi\colon Y\to X$ be a $G$-invariant morphism of
$S$-schemes such that $\cO_X\to(\pi_*\cO_Y)^G$
 is an isomorphism.

\subsection{Tame stacks}\label{sec:tame-stacks}

\subsubsection{Coarse moduli spaces and tameness}
Let $\cM$ be an algebraic stack over $S$. A \emph{coarse moduli space} of~$\cM$ is a
morphism $\rho\colon\cM\to\sfM$ to an
algebraic space over $S$ that is initial among morphisms from~$\cM$ to algebraic spaces over $S$ and induces, for
every algebraically closed field~$\Omega$, a bijection from the set of isomorphism classes
of~$\cM(\Omega)$ onto~$\sfM(\Omega)$~\cite[\S1]{conrad_keel_mori_via_stacks}. 
If $\cM$ is  locally of finite
presentation over $S$ and has finite inertia, then a coarse moduli space exists, and $\rho$
is proper~\cite[Thm.~1.1]{conrad_keel_mori_via_stacks}.
The following definition is taken from 
Abramovich--Olsson--Vistoli~\cite[Def.~3.1]{abramovich_olsson_vistoli_tame_stacks}.
\begin{definition}[Tame stack]\label{def:tame-stack}
An algebraic stack $\cM$ over $S$ is
\emph{tame} if it has a coarse moduli space~$\rho\colon\cM\to\sfM$ and the functor
$\rho_*\colon\Qcoh(\cM)\to\Qcoh(\sfM)$ is exact. 
\end{definition}

\subsubsection{Quotient stacks and stabilizers}\label{sec:quotient-stacks}
We now describe tameness for the \emph{quotient stack}
$[Y/G]$~\cite[\href{https://stacks.math.columbia.edu/tag/044Q}{Tag~044Q}]{stacks-project}, which  is an
algebraic stack, since the source $\mathrm{pr}_1$ and the target $a$ of the groupoid
$Y\times_SG\rightrightarrows Y$ of the action are finite locally
free~\cite[\href{https://stacks.math.columbia.edu/tag/06FI}{Tag~06FI}]{stacks-project}. The
canonical morphism $q\colon Y\to[Y/G]$ is a $G$-torsor, with $Y\times_{[Y/G]}Y\isom
Y\times_SG$~\cite[\href{https://stacks.math.columbia.edu/tag/04M9}{Tag~04M9}]{stacks-project}, and
$\pi=\rho\circ q$ for a morphism $\rho\colon[Y/G]\to X$. If $\pi$ is affine, then $\rho$ is the
coarse moduli space of~$[Y/G]$ by~\cite[Thm.~3.1]{conrad_keel_mori_via_stacks}, since
$\cO_X=(\pi_*\cO_Y)^G$. In this case, $[Y/G]$ is tame if and only if the functor
$\rho_*\colon\Qcoh([Y/G])\to\Qcoh(X)$ is exact.
The quasi-coherent sheaves $\mcF$ on $[Y/G]$ are the quasi-coherent $G$-equivariant
$\cO_Y$-modules~\cite[\href{https://stacks.math.columbia.edu/tag/06WT}{Tag~06WT}]{stacks-project}.
By descent along~$q$, the sections of $\rho_*\mcF$ over an open $U\subseteq X$ are the
$G$-invariant sections of $q^*\mcF$ over~$\pi^{-1}(U)$. In particular,
$\rho_*\cO_{[Y/G]}=(\pi_*\cO_Y)^G=\cO_X$. If $U=\Spec A$ and $\pi^{-1}(U)=\Spec B$ are affine and
$\mcF$ corresponds over $\rho^{-1}(U)$ to the $G$-equivariant $B$-module~$M$, then $\rho_*\mcF$
corresponds over $U$ to the $A$-module~$M^G$ since invariants commute with localization. Hence, if
$\pi$ is affine, then $[Y/G]$ is tame if $X$ is covered by
affine opens $U=\Spec A$, with $\pi^{-1}(U)=\Spec B$, for which the functor $M\mapsto M^G$ from
$G$-equivariant $B$-modules to $A$-modules is exact. 

The pullback along~$q$ of the inertia of~$[Y/G]$ is the stabilizer group scheme
$\{(z,g)\,:\,zg=z\}$~\cite[\href{https://stacks.math.columbia.edu/tag/06PC}{Tag~06PC} \&
\href{https://stacks.math.columbia.edu/tag/0448}{Tag~0448}]{stacks-project}. Since this stabilizer is the preimage of the
diagonal of $Y$ over $X$ under $Y\times_SG\to Y\times_XY$, $(z,g)\mapsto(zg,z)$,
 it is
closed in the finite $Y$-scheme $Y\times_SG$ if $\pi$ is separated, e.g.\ affine.
For a field~$\Omega$ and an $\Omega$-point $y\colon\Spec\Omega\to Y$, the \emph{stabilizer} of
$y$ is
the pullback
along~$y$ of the stabilizer group scheme. 
Hence it is a closed
subgroup scheme of $G_\Omega$ if $\pi$ is separated, e.g.\ affine. 
We regard a point $y$ of $Y$
as a $\kappa(y)$-point, with stabilizer $G_y\subseteq G_{\kappa(y)}$. 
The formation of the
stabilizer commutes with extension of the field~$\Omega$. Let $\xi_y\coloneqq q(y)\in[Y/G](\Omega)$.
The group scheme $\Aut_\Omega(\xi_y)$ is by definition the pullback of the inertia of $[Y/G]$ along
$\xi_y=q\circ y$~\cite[\S3]{abramovich_olsson_vistoli_tame_stacks}, hence the pullback along~$y$
of the stabilizer group scheme. 
Thus $\Aut_\Omega(\xi_y)=G_y$. If $\Omega$ is algebraically closed,
every object $\xi$ of $[Y/G](\Omega)$ is isomorphic to $\xi_y$ for some $y\in Y(\Omega)$.

If $\pi$ is affine and locally of finite
presentation, e.g.\ finite with $X$ locally
Noetherian~\cite[\href{https://stacks.math.columbia.edu/tag/01TX}{Tag~01TX}]{stacks-project}, then
$\rho$ is locally of finite presentation, since $q$ is flat, surjective and locally of finite
presentation~\cite[\href{https://stacks.math.columbia.edu/tag/06Q9}{Tag~06Q9}]{stacks-project}.
Moreover, $[Y/G]$ then has finite inertia by~\cite[\href{https://stacks.math.columbia.edu/tag/04XD}{Tag~04XD}]{stacks-project}, since its pullback
along~$q$ is the stabilizer group scheme, which is finite over~$Y$.
Hence the assumptions of~\cite[\S3]{abramovich_olsson_vistoli_tame_stacks} are met, and $[Y/G]$ is tame if and only if
$\Aut_\Omega(\xi_y)=G_y$ is linearly reductive for every point $y$ of~$Y$ by~\cite[Prop.~2.4 \& Thm.~3.2]{abramovich_olsson_vistoli_tame_stacks}.

\subsection{Tame actions}\label{sec:trace}

\subsubsection{Integrals}\label{sec:integrals}
Recall from~\cite[\S4.1]{vial_fundamental_group_schemes_gFr} that the action of $G$ on itself via left multiplication induces a descent datum on 
the relative dualizing sheaf
$\omega_{G/S}\coloneqq\cHom_{\cO_S}(p_*\cO_G,\cO_S)$, thereby showing that it is an invertible $\cO_G$-module, isomorphic
to $p^*\int_G$ for the invertible $\cO_S$-module $\int_G\coloneqq e^*\omega_{G/S}$, where $e$ is the
unit section of~$G$. 
The global sections of $\int_G$ are invariant under left
multiplication and are called the \emph{left integrals}. Let $\Tr_G\colon p_*\cO_G \to \cO_S$ be
a left integral. On points, invariance under left multiplication reads $\Tr_G\bigl(h\mapsto
u(gh)\bigr)=\Tr_G(u)$ for all $S$-schemes $T$, $u\in\cO(G_T)$ and $g\in G(T)$.
In Hopf-algebraic terms, it reads $(\id\otimes\Tr_G)\circ\Delta=\eta\circ\Tr_G$.
 If $\Pic(S)=0$, e.g.\ if $S=\Spec R$ for a local ring~$R$, we may and do choose $\Tr_G$
generating~$\int_G$, and then 
	\begin{equation}\label{eq:omega-G}
	p_*\cO_G \stackrel{\simeq}{\longrightarrow}\omega_{G/S}, \quad s\mapsto\Tr_G(s\cdot-)
	\end{equation}
	is an isomorphism of $p_*\cO_G$-modules.
Moreover, $\Tr_G$ is surjective.
Indeed, writing $p_*e^{\sharp}=\Tr_G(f\cdot-)$ for some $f\in\cO(G)$
by~\eqref{eq:omega-G}, we get $\Tr_G(f)=(p_*e^{\sharp})(1)=1$.

\subsubsection{The equivariant trace}\label{sec:trace-construction}
Let $$\Tr_{Y\times_SG/Y}\colon\mathrm{pr}_{1*}\cO_{Y\times_SG}\to\cO_Y$$ be the pullback of $\Tr_G$
along $Y\to S$, where $\mathrm{pr}_{1*}\cO_{Y\times_SG}$ identifies with the pullback of
$p_*\cO_G$ by~\cite[\href{https://stacks.math.columbia.edu/tag/02KG}{Tag~02KG}]{stacks-project}. It is
surjective if $\Tr_G$ is. If $S=\Spec R$, it is $\id_Y\otimes_R\Tr_G\colon\cO_Y\otimes_R\cO(G)\to\cO_Y$.

Since $yh=(yg)(g^{-1}h)$, the isomorphism $(\mathrm{pr}_1,a)\colon Y\times_SG\isom
Y\times_{[Y/G]}Y$, $(y,h)\mapsto(y,yh)$, identifies the action of $G$ on the first factor with
\[
b\colon(Y\times_SG)\times_SG\longrightarrow Y\times_SG,\qquad\bigl((y,h),g\bigr)\longmapsto(yg,g^{-1}h).
\]
 Thus, in the cartesian square
\begin{equation}\label{eq:self-base-change}
\begin{tikzcd}
	Y\times_SG \arrow[r, "\mathrm{pr}_1"] \arrow[d, "a"'] \arrow[loop above, "b"] & Y \arrow[d, "q"] \arrow[loop above, "a"] \\
	Y \arrow[r, "q"'] & {[Y/G]}
\end{tikzcd}
\end{equation} 
the vertical arrows are $G$-torsors for the indicated actions and 
the base change $\mathrm{pr}_1$ of $q$ along itself is $G$-equivariant for the action $b$ on
$Y\times_SG$ and the action $a$ on~$Y$. 
By flat base change along~$q$~\cite[\href{https://stacks.math.columbia.edu/tag/0GQQ}{Tag~0GQQ}]{stacks-project},
the quasi-coherent sheaf $q_*\cO_Y$ on $[Y/G]$ corresponds to the $G$-equivariant $\cO_Y$-module
$\mathrm{pr}_{1*}\cO_{Y\times_SG}$, whose coaction is induced by~$b$. 
The following construction recovers the trace $\Tr_{Y/X}$
of~\cite[Def.-Prop.~4.1]{vial_fundamental_group_schemes_gFr}. For $S$ the spectrum of an
algebraically closed field of positive characteristic,
Carvajal-Rojas~\cite[\S3.1]{carvajal_rojas_finite_torsors_over_strongly_f_regular_singularities}
first constructed it by gluing the trace map of Hopf algebra
theory~\cite[(1.1)]{cohen_fischman_semisimple_extensions}.

\begin{defproposition}\label{prop:trace}
	The map $\Tr_{Y\times_SG/Y}\colon\mathrm{pr}_{1*}\cO_{Y\times_SG}\to\cO_Y$ is $G$-equivariant. 
	In
	particular, it descends to an $\cO_{[Y/G]}$-linear map
	\[
	\Tr_{Y/[Y/G]}\colon q_*\cO_Y\longrightarrow\cO_{[Y/G]},
	\]
	the \emph{equivariant trace}, which is surjective if $\Tr_G$ is.
	 Its pushforward along $\rho$ is the \emph{trace} of the
	action
	\[
	\Tr_{Y/X}\coloneqq\pi_*\Tr_{Y\times_SG/Y}\circ\pi_*a^{\sharp}\colon\ \pi_*\cO_Y\longrightarrow\cO_X.
	\]
	If $S=\Spec R$, $Y=\Spec B$ and $X=\Spec A$, the trace is
	$\Tr_{B/A}\coloneqq(\id_B\otimes\Tr_G)\circ a^{\sharp}\colon B\to A$.
\end{defproposition}
\begin{proof}
	The statement is local on~$S$, so we may assume that $S=\Spec R$ is affine.
	As $b$ is the product of the action $a$ on $Y$ and of the right action $a_G\colon (h,g) \mapsto h\cdot g\coloneqq g^{-1}h$
	on~$G$, the $G$-equivariant $\cO_Y$-module $\mathrm{pr}_{1*}\cO_{Y\times_RG}$ is the tensor
	product of $\cO_Y$ with the representation $\cO(G)$ of $G$ induced by $a_G$. It is therefore enough to show that $\Tr_G\colon \cO(G) \to R$ is a $G$-equivariant morphism, i.e.\ that $\Tr_G\bigl(h\mapsto u(g^{-1}h)\bigr)=\Tr_G(u)$
	for all $u\in\cO(G_T)$ and $g\in G(T)$, which is the invariance of $\Tr_G$ under left multiplication applied to~$g^{-1}$. 
	In Hopf-algebraic terms the
	representation $\cO(G)$ above has coaction $a_G^{\sharp}=\sigma\circ(I\otimes\id)\circ\Delta$, and we have
	\[
	(\Tr_G\otimes\id)\circ a_G^{\sharp}=I\circ(\id\otimes\Tr_G)\circ\Delta=I\circ\eta\circ\Tr_G=\eta\circ\Tr_G,
	\]
	where the first equality uses $(\Tr_G\otimes\id)\circ\sigma=\id\otimes\Tr_G$, the second uses the left-invariance of $\Tr_G$ and the third uses $I\circ\eta=\eta$.

Under $\rho_*q_*\cO_Y=\pi_*\cO_Y$, a section of $q_*\cO_Y$ over
	$\rho^{-1}(U)$, for an open $U\subseteq X$, is a function $s$ on $\pi^{-1}(U)$, and its pullback
	along $q$ is the function $a^{\sharp}(s)$ on $\pi^{-1}(U)\times_RG$ since $(\mathrm{pr}_1,a)$
	identifies the second projection $Y\times_{[Y/G]}Y\to Y$ with~$a$. 
Since
	$\rho_*\cO_{[Y/G]}=\cO_X$, the pushforward of $\Tr_{Y/[Y/G]}$ along
	$\rho$ is therefore $(\id_Y\otimes\Tr_G)\circ\pi_*a^{\sharp}$. 
\end{proof}

\subsubsection{Trace duality}
The construction of \cref{prop:trace} only uses that $\Tr_G$ is $\cO_S$-linear and a left integral.
 It therefore defines a surjective morphism
$$\tau\colon\ q_*\cO_Y\otimes_{\cO_S}\int_G\longrightarrow\cO_{[Y/G]}$$
which, locally on~$S$,  gives
$\Tr_{Y/[Y/G]}\colon q_*\cO_Y \to \cO_{[Y/G]}$ for a generator $\Tr_G$ of~$\int_G$. 
Note that $\tau= \mathrm{ev}_q \circ \vartheta$, where
$$\mathrm{ev}_q\colon\cHom_{\cO_{[Y/G]}}(q_*\cO_Y,\cO_{[Y/G]})\longrightarrow\cO_{[Y/G]},\qquad\phi\longmapsto\phi(1),$$
is the evaluation and where
\[
\vartheta\colon q_*\cO_Y\otimes_{\cO_S}\int_G\longrightarrow\cHom_{\cO_{[Y/G]}}(q_*\cO_Y,\cO_{[Y/G]}),\qquad
s\otimes\lambda\longmapsto\tau(s\cdot-\otimes\lambda),
\]
is an isomorphism since, locally on~$S$, its pullback along~$q$ is the base change along $Y\to S$ of
the isomorphism~\eqref{eq:omega-G}, for a
generator $\Tr_G$ of~$\int_G$. 

Pushing forward along $\rho$ yields a morphism
$$t\coloneqq \rho_*\tau \colon \ \pi_*\cO_Y \otimes_{\cO_S} \int_G \longrightarrow \cO_X$$
which, locally on $S$,  is
$\Tr_{Y/X}$ for a generator $\Tr_G$ of~$\int_G$. 
Note that $t = \rho_*\mathrm{ev}_q \circ \rho_*\vartheta$ and that $\rho_*\vartheta$ is an isomorphism.
Following
Carvajal-Rojas~\cite[Def.~3.14]{carvajal_rojas_finite_torsors_over_strongly_f_regular_singularities}, we define
tameness by the surjectivity of the trace\,:

\begin{definition}[Tame action]\label{def:tame-action}
The action of $G$ on $Y$ over $S$ is \emph{tame} if any of the following equivalent conditions holds\,:
\begin{enumerate}
	\item \label{item:tame-trace} locally on~$S$, $\Tr_{Y/X}$ is surjective for a generator $\Tr_G$ of~$\int_G$\,;
\item \label{item:tame-t} $t\colon \pi_*\cO_Y \otimes_{\cO_S} \int_G \rightarrow \cO_X$ is surjective\,;
\item \label{item:tame-ev} $\rho_* \mathrm{ev}_q$ is surjective.
\end{enumerate}
\end{definition}
The third characterization of tameness has the advantage of being trace-free.

\subsection{The two notions of tameness agree}\label{sec:comparison}

We prove the equivalence \labelcref{item:B-stack}$\Leftrightarrow$\labelcref{item:B-trace} of \cref{thm:B}. The proof of \labelcref{item:B-trace}$\Rightarrow$\labelcref{item:B-stack} is 
the projector argument of~\cite[Lem.~2.3]{chinburg_erez_pappas_taylor_tame_actions} in terms
of~$[Y/G]$.

\begin{proposition}\label{prop:tame} 
Assume that $\pi\colon Y\to X$ is affine. Then the following two statements are equivalent\,:
	\begin{enumerate}
	\item \label{item:B-stack'} the quotient stack $[Y/G]$ is tame in the sense of \cref{def:tame-stack}\,;
	\item \label{item:B-trace'} the action of $G$ on $Y$ is tame in the sense of \cref{def:tame-action}.
\end{enumerate}
\end{proposition}
\begin{proof}
	Since $\pi$ is affine, $[Y/G]$ is tame if and only if the functor
	$\rho_*\colon\Qcoh([Y/G])\to\Qcoh(X)$ is exact, by~\S\ref{sec:quotient-stacks}.
	
	\labelcref{item:B-stack'}$\Rightarrow$\labelcref{item:B-trace'}. Since $\tau$ is surjective and $\rho_*$ is exact,
	$t=\rho_*\tau$ is surjective.
	
	\labelcref{item:B-trace'}$\Rightarrow$\labelcref{item:B-stack'}. 
	If
	$t$ is surjective, then $1$ lifts locally on~$X$ to sections of
	$\pi_*\cO_Y\otimes_{\cO_S}\int_G=\rho_*(q_*\cO_Y\otimes_{\cO_S}\int_G)$. Since exactness of $\rho_*$ is
	local on~$X$, we may assume that $\tau(s)=1$ for a global section $s$ of
	$q_*\cO_Y\otimes_{\cO_S}\int_G$. For a quasi-coherent sheaf $\mcF$ on~$[Y/G]$, the projection
	formula $q_*q^*\mcF\isom q_*\cO_Y\otimes_{\cO_{[Y/G]}}\mcF$ for the affine morphism~$q$ turns
	$\tau\otimes\id_{\mcF}$ into a splitting $\tau_{\mcF}\colon q_*q^*\mcF\otimes_{\cO_S}\int_G\to\mcF$ of the morphism $\mcF\to q_*q^*\mcF\otimes_{\cO_S}\int_G$, $x\mapsto s\otimes x$, both natural in~$\mcF$.
	Hence $\rho_*\mcF$ is a natural direct summand of
	$\rho_*(q_*q^*\mcF\otimes_{\cO_S}\int_G)=\pi_*q^*\mcF\otimes_{\cO_S}\int_G$, which is exact in~$\mcF$
	since $q$ is flat, $\pi$ is affine and $\int_G$ is invertible. Therefore $\rho_*$ is exact. 
\end{proof}

\subsection{Tame actions and linearly reductive stabilizers}\label{sec:tame-stabilizers}
We prove the equivalence \labelcref{item:B-trace}$\Leftrightarrow$\labelcref{item:B-lr-stab} of  \cref{thm:B}.

\begin{proposition}\label{prop:tame-stabilizers}
	 Assume that $\pi\colon Y \to X$ is affine. 
	 Let $y$ be a point of~$Y$. Then the
	stabilizer $G_y$ is linearly reductive if and only if the action of~$G$ on $\pi^{-1}(U)$ is
	tame for some open neighborhood $U$ of~$\pi(y)$ in~$X$. In particular, the action of~$G$
	on~$Y$ is tame if and only if the stabilizer $G_y$ is linearly reductive for every point $y$
	of~$Y$.
\end{proposition}
\begin{proof}
	Let $x\coloneqq\pi(y)$ and $\kappa\coloneqq\kappa(y)$. Both conditions are local at~$x$
	and at its image in~$S$. Since $\pi$ is affine, we may therefore assume that
	$S=\Spec R$, $X=\Spec A$ and $Y=\Spec B$ are affine, and that $\Tr_G$ generates~$\int_G$. Let
	$\mathrm{ev}_y\colon B\to\kappa$ be the evaluation at~$y$. The image of the
	$A$-linear map $\Tr_{B/A}$ is an ideal of~$A$, and the prime ideal of~$x$ is
	$A\cap\ker(\mathrm{ev}_y)$. Hence the action is tame over an open neighborhood of~$x$ if and
	only if $\Tr_{B/A}(B)\nsubseteq\ker(\mathrm{ev}_y)$, i.e.\ if and only if
	$\mathrm{ev}_y\circ\Tr_{B/A}\neq0$.

	The formation of $\Tr_{B/A}$ commutes with base change along $R\to\kappa$, and
	$B\otimes_R\kappa$ is spanned over~$\kappa$ by the elements $b\otimes1$. Hence the condition
	$\mathrm{ev}_y\circ\Tr_{B/A}\neq0$ and the stabilizer~$G_y$ do not change if we replace $S$,
	$G$, $Y$ and~$X$ by $\Spec\kappa$, $G_\kappa$, $Y_\kappa$ and $\Spec(B\otimes_R\kappa)^{G_\kappa}$.
	We may therefore assume that $R=\kappa$ and that $y$ is a $\kappa$-point of~$Y$. 
	Writing
	$o_y\colon G\to Y$, $g\mapsto yg$, we have
	$o_y^{\sharp}=(\mathrm{ev}_y\otimes\id)\circ a^{\sharp}$. By definition of~$\Tr_{B/A}$, we obtain
	\begin{align*}
	\mathrm{ev}_y\circ\Tr_{B/A}
	&=\mathrm{ev}_y\circ(\id_B\otimes\Tr_G)\circ a^{\sharp}\\
	&=\Tr_G\circ(\mathrm{ev}_y\otimes\id)\circ a^{\sharp}\\
	&=\Tr_G\circ o_y^{\sharp}.
	\end{align*}
	Hence the action is tame over an open neighborhood of~$x$ if and only if
	$\Tr_G\circ o_y^{\sharp}$ is a nonzero map.
	
	On the other hand, $\mathrm{Im}\bigl(o_y^{\sharp}\colon B\to\cO(G)\bigr)=\cO(G)^H$, where
	$H\coloneqq G_y$ acts freely on~$G$ on the right by $g\cdot h\coloneqq h^{-1}g$. Indeed, the
	morphism $f\colon G\to G/H\coloneqq\Spec\cO(G)^H$ is an $H$-torsor by
	\cref{lem:torsor-criterion}, and $o_y=j\circ f$ for a monomorphism $j\colon G/H\to Y$.
	Since  $\cO(G/H)$ is a finite-dimensional $\kappa$-vector space, $j$ is finite and hence a closed
	immersion~\cite[\href{https://stacks.math.columbia.edu/tag/03BB}{Tag~03BB}]{stacks-project},
	and $\mathrm{Im}(o_y^{\sharp})=\mathrm{Im}(f^{\sharp})=\cO(G)^H$.

	We now compute $\Tr_G\bigl(\cO(G)^H\bigr)$. Let $\Tr_H$ be a generator of~$\int_H$, and let
	$a_H\colon G\times_\kappa H\to G$ be the action  of~$H$ on~$G$ given by $(g,h)\mapsto h^{-1}g$. 
	We have
	\begin{align*}
	\Tr_G\bigl(\cO(G)^H\bigr)
	&=\Tr_G\bigl(\Tr_{G/(G/H)}(\cO(G))\bigr)\\
	&=(\Tr_G\otimes\Tr_H)\bigl(a_H^{\sharp}(\cO(G))\bigr)\\
	&=\Tr_H(1)\,\Tr_G\bigl(\cO(G)\bigr)\\
	&=\Tr_H(1)\,\kappa.
	\end{align*}
	The first equality holds since $\Tr_{G/(G/H)}$ is surjective by \cref{prop:trace}.
	The second one holds since
	$\Tr_{G/(G/H)}=(\id\otimes\Tr_H)\circ a_H^{\sharp}$, the third one since $\Tr_G$ is a left
	integral, and the last one since $\Tr_G$ is surjective.
	
	Therefore the action is tame over an open neighborhood of~$x$ if and only if
	$\Tr_H(1)\neq0$. By Maschke's theorem~\cite[Lem.~5.1]{vial_fundamental_group_schemes_gFr},
	this holds if and only if $H$ is linearly reductive. This proves the first statement. The
	second one follows, since tameness is local on~$X$ and $\pi=\rho\circ q$ is surjective, as $q$
	is a torsor and $\rho$ is a coarse moduli space.
\end{proof}

\subsection{Tame actions and splittings}
We now characterize tameness by splittings of~$q^{\sharp}$ locally on~$X$. In the affine case, \cref{rmk:total-integral} below
relates the existence of splitting of $q^\sharp$ locally on $X$ to the definition of tameness of Chinburg--Erez--Pappas--Taylor~\cite[Def.~2.1]{chinburg_erez_pappas_taylor_tame_actions}.

\begin{proposition}\label{prop:tame-splitting}
	The following two statements are equivalent\,:
	\begin{enumerate}
\item The action of $G$ on $Y$ is tame\,;
\item $q^{\sharp}\colon\cO_{[Y/G]}\to q_*\cO_Y$ splits
locally on~$X$.
	\end{enumerate}
Moreover, if $X$ and $Y$ are affine, then the action is
tame if and only if $q^{\sharp}$ splits.
\end{proposition}
\begin{proof}
Let $U\subseteq X$ be open. An $\cO_{[Y/G]}$-linear map $r\colon q_*\cO_Y\to\cO_{[Y/G]}$ over
$\rho^{-1}(U)$ is a splitting of~$q^{\sharp}$ if and only if $r(1)=1$. Via the isomorphism~$\vartheta$,
the splittings of $q^{\sharp}$ over $\rho^{-1}(U)$ are therefore the maps $\tau(s\cdot-)$ for
the sections $s$ of $q_*\cO_Y\otimes_{\cO_S}\int_G$ over~$\rho^{-1}(U)$ with $\tau(s)=1$.
These are the sections $s$ of $\pi_*\cO_Y\otimes_{\cO_S}\int_G$ over~$U$ with $t(s)=1$,
since $t=\rho_*\tau$. Hence $q^{\sharp}$ splits over $\rho^{-1}(U)$ if and only if $1$ lies in the
image of $t$ over~$U$. 
This settles (i)$\Leftrightarrow$(ii).
To conclude, in the case $X$ and $Y$ are affine, we simply note that $\pi_*\cO_Y\otimes_{\cO_S}\int_G$ is quasi-coherent.
\end{proof}

The proof of \cref{thm:B} is now complete.

\begin{remark}[Tameness and existence of total integrals]\label{rmk:total-integral}
Assume that $S=\Spec R$, $Y=\Spec B$ and $X=\Spec A$ are affine.
In that situation, the splittings of $q^{\sharp}\colon\cO_{[Y/G]}\to q_*\cO_Y$ correspond to the \emph{total
integrals}, i.e.\ to the $R$-linear maps
$\alpha\colon\cO(G)\to B$ with $\alpha(1)=1$ and $a^{\sharp}\circ\alpha=(\alpha\otimes\id)\circ\Delta$.
In particular, $q^{\sharp}$ splits if and only if there is a total integral, which
is~\cite[Prop.~2.8, (a)$\Leftrightarrow$(b)]{chinburg_erez_pappas_taylor_tame_actions}.
Let us spell out the argument in our setting.
By flat base change in the cartesian
square~\eqref{eq:self-base-change}, the $\cO_{[Y/G]}$-module
$q_*\cO_Y$ corresponds to the $G$-equivariant $B$-module $B\otimes_R\cO(G)$, whose coaction is induced by~$b$, and $q^{\sharp}$ corresponds to $\mathrm{pr}_1^{\sharp}\colon s\mapsto s\otimes1$.
Hence the splittings of $q^{\sharp}$ correspond to the $R$-linear maps $\beta\colon\cO(G)\to B$ with
$\beta(1)=1$ such that the $B$-linear map $s\otimes f\mapsto s\,\beta(f)$ is $G$-equivariant. Since $b$ acts
on~$G$ by $h\mapsto g^{-1}h$, such a map $\beta$ is $G$-equivariant if and only if
$\alpha(f)\coloneqq\beta\bigl(h\mapsto f(h^{-1})\bigr)$ satisfies
$a^{\sharp}\circ\alpha=(\alpha\otimes\id)\circ\Delta$.
In Hopf-algebraic terms, the equivariance reads $a^{\sharp}\circ\beta=(\beta\otimes\id)\circ\sigma\circ(I\otimes\id)\circ\Delta$.
Since $\alpha=\beta\circ I$ and $\Delta\circ I=\sigma\circ(I\otimes I)\circ\Delta$, this is
$a^{\sharp}\circ\alpha\circ I=(\alpha\otimes\id)\circ\Delta\circ I$, i.e.\ $a^{\sharp}\circ\alpha=(\alpha\otimes\id)\circ\Delta$.

If $\Tr_G$ generates~$\int_G$,
 \cref{prop:tame-splitting} therefore establishes that $\Tr_{B/A}$ is
 surjective if and only if there is a total integral. 
 This recovers a result of
Cohen--Fischman~\cite[Prop.~1.5(1)]{cohen_fischman_semisimple_extensions} in the special situation of group schemes acting
on affine schemes.
 The existence of a total integral is the original definition of tameness by
Chinburg--Erez--Pappas--Taylor~\cite[Def.~2.1]{chinburg_erez_pappas_taylor_tame_actions}. 
\end{remark}

\subsection{A slight generalization}\label{sec:finite-covers}
\cref{thm:finite-covers} below recovers  \cref{thm:B} under the additional assumption that $\pi$ is locally of finite presentation. 
The proof of the equivalence of \labelcref{item:B-stack}, \labelcref{item:B-trace} and~\labelcref{item:B-splitting} in \cref{thm:B} extends to any finite locally free cover, by 
using the trace-free characterization of a tame action given in \cref{def:tame-action}\labelcref{item:tame-ev}. On the other hand, we cannot obtain the equivalence with \labelcref{item:B-lr-stab} by elementary methods and we rely on the local structure of tame stacks due to
Abramovich--Olsson--Vistoli~\cite[Thm.~3.2]{abramovich_olsson_vistoli_tame_stacks}.

\begin{theorem}\label{thm:finite-covers}
Let $\cM$ be an algebraic stack, locally of finite presentation over~$S$, with finite inertia and
coarse moduli space $\rho\colon\cM\to X$. Let $f\colon Z\to\cM$ be a finite,
locally free and surjective morphism from an algebraic space~$Z$, and let
$$\mathrm{ev}_f\colon \cHom_{\cO_{\cM}}(f_*\cO_Z,\cO_{\cM})\longrightarrow\cO_{\cM},\qquad
\phi\longmapsto\phi(1),$$
be the evaluation. The following are then equivalent\,:
\begin{enumerate}
	\item \label{item:cover-tame} $\cM$ is tame\,;
	\item \label{item:cover-ev} $\rho_*\mathrm{ev}_f$ is surjective\,;
	\item \label{item:cover-split} $f^{\sharp}\colon \cO_{\cM} \to f_*\cO_Z$ splits \'etale locally on~$X$\,;
	\item \label{item:cover-lr} for every algebraically closed field~$\Omega$ and every object $\xi$ of~$\cM(\Omega)$, 
	the group scheme $\Aut_\Omega(\xi)$ is linearly reductive.
\end{enumerate}
\end{theorem}
\begin{proof}
The morphism $\rho\circ f$ is proper and quasi-finite, since $f$ is finite and $\rho$ is proper and
quasi-finite~\cite[Thm.~1.1(2)]{conrad_keel_mori_via_stacks}. Hence $\rho\circ f$ is
finite~\cite[\href{https://stacks.math.columbia.edu/tag/0A4X}{Tag~0A4X}]{stacks-project}. Moreover,
$f^{\sharp}\colon\cO_{\cM}\to f_*\cO_Z$ splits locally on~$\cM$, since $f$ is finite, locally free and
surjective. Thus $\mathrm{ev}_f$ is surjective.

For an \'etale morphism $U\to X$, let $\rho_U\colon\cM_U\coloneqq\cM\times_XU\to U$ and
$f_U\colon Z_U\to\cM_U$ be the base changes. Then 
the sections $\phi$ of
$\rho_*\cHom_{\cO_{\cM}}(f_*\cO_Z,\cO_{\cM})$ over~$U$ with $\phi(1)=1$ are the splittings
of~$f_U^{\sharp}$. This settles \labelcref{item:cover-ev}$\Leftrightarrow$\labelcref{item:cover-split}. 
For a quasi-coherent sheaf $\mcF$ on~$\cM_U$, a splitting $r$ of $f_U^{\sharp}$ makes
$\mcF$ a natural direct summand of $f_{U*}f_U^*\mcF\isom f_{U*}\cO_{Z_U}\otimes_{\cO_{\cM_U}}\mcF$,
via $r\otimes\id_{\mcF}$. Since $f_U$ is flat and $\rho_U\circ f_U$ is affine,
$(\rho_U\circ f_U)_*f_U^*\mcF$ is exact in~$\mcF$, and hence so is $\rho_{U*}\mcF$. Therefore
\labelcref{item:cover-split} implies \labelcref{item:cover-tame}, since exactness of $\rho_*$ is
\'etale local on~$X$. Conversely, \labelcref{item:cover-tame} implies \labelcref{item:cover-ev}
since $\mathrm{ev}_f$ is surjective.
Finally, \labelcref{item:cover-tame}$\Leftrightarrow$\labelcref{item:cover-lr} 
is~\cite[Thm.~3.2, (a)$\Leftrightarrow$(b)]{abramovich_olsson_vistoli_tame_stacks}.
\end{proof}

\section{Proof of \texorpdfstring{\cref{thm:A}}{Theorem A}}\label{sec:proof-A}

\subsection{Quasi-torsor covers}\label{sec:quasitorsors}
Let $G$ be a finite locally free group scheme over a scheme $S$ and
let $X$ be an integral normal locally Noetherian $S$-scheme.
As in~\cite[Def.~3.1]{vial_fundamental_group_schemes_gFr}, we define a \emph{quasi-torsor cover} of $X$
under $G$ to be a finite surjective morphism $\pi\colon Y\to X$ such that $\pi_*\cO_Y$ is reflexive,
together with an action of $G$ on $\pi^{-1}(U)$ which makes $\pi^{-1}(U)\to U$ a $G$-torsor, for
some big open $U\subseteq X$. 
The action extends uniquely
to an action of $G$ on $Y$ over~$X$~\cite[Rmk.~3.5]{vial_fundamental_group_schemes_gFr}, and
$\cO_X=(\pi_*\cO_Y)^G$~\cite[Rmk.~3.6]{vial_fundamental_group_schemes_gFr}. 
If the regular
locus $X^{\reg}$ of~$X$ is open, e.g.\ if $X$ is excellent, then every quasi-torsor cover of~$X$
under~$G$ restricts to a $G$-torsor over~$X^{\reg}$ by purity~\cite[Lem.~2]{moret-bailly_purete}\,;
see~\cite[Prop.~3.7]{vial_fundamental_group_schemes_gFr}. Conversely, every $G$-torsor over a big
open $U\subseteq X$ extends to a quasi-torsor cover of~$X$
under~$G$~\cite[Prop.~3.7]{vial_fundamental_group_schemes_gFr}, uniquely up to $G$-equivariant
isomorphism~\cite[Lem.~3.4]{vial_fundamental_group_schemes_gFr}.
The main property
of quasi-torsor covers that we use is the following\,:

\begin{lemma}[{\cite[Cor.~3.13]{carvajal_rojas_finite_torsors_over_strongly_f_regular_singularities}} and {\cite[Lem.~4.2]{vial_fundamental_group_schemes_gFr}}]\label{lem:trace-generates}
	Assume that $\int_G$ admits a generator~$\Tr_G$, e.g.\ that $S=\Spec R$ for a local ring $R$.
	Let $\pi\colon Y\to X$ be a quasi-torsor cover under~$G$. Then the trace $\Tr_{Y/X}$ freely
	generates $\omega_{Y/X}\coloneqq\cHom_{\cO_X}(\pi_*\cO_Y,\cO_X)$ as a $\pi_*\cO_Y$-module, i.e.\
	the map $$\pi_*\cO_Y\to\omega_{Y/X}, \quad s\mapsto\Tr_{Y/X}(s\cdot-)$$ is an isomorphism. \qed
\end{lemma}

The following is the analogue of \cref{prop:tame-splitting} for~$\pi$.

\begin{proposition}\label{prop:tame-pi-splitting}
	Let $G$ act on an $S$-scheme~$Y$, and let $\pi\colon Y\to X$ be a $G$-invariant morphism of
	$S$-schemes such that $\cO_X\to(\pi_*\cO_Y)^G$
	is an isomorphism. Consider the following two statements\,:
	\begin{enumerate}
		\item \label{item:split-tame} the action of $G$ on $Y$ is tame\,;
		\item \label{item:split-splitting} $\pi^{\sharp}\colon\cO_X\to\pi_*\cO_Y$ splits locally on~$X$.
	\end{enumerate}
	Then \labelcref{item:split-tame}$\Rightarrow$\labelcref{item:split-splitting}, and
	\labelcref{item:split-tame}$\Leftrightarrow$\labelcref{item:split-splitting} if $\pi$ is a
	quasi-torsor cover under~$G$.
\end{proposition}
\begin{proof}
	Since both conditions are local on~$S$, we may assume that $\Tr_G$ generates~$\int_G$.

	\labelcref{item:split-tame}$\Rightarrow$\labelcref{item:split-splitting}.
	By~\labelcref{item:split-tame}, locally on~$X$ there is $s_0$ with $\Tr_{Y/X}(s_0)=1$, and then
	$\Tr_{Y/X}(s_0\cdot-)$ is a splitting of~$\pi^{\sharp}$.

	\labelcref{item:split-splitting}$\Rightarrow$\labelcref{item:split-tame} for a quasi-torsor
	cover~$\pi$. A splitting $r$ of $\pi^{\sharp}$ over an open $U\subseteq X$ is of the form
	$\Tr_{Y/X}(s_0\cdot-)$ by \cref{lem:trace-generates}, and then $\Tr_{Y/X}(s_0)=r(1)=1$.
\end{proof}

\subsection{The trace over local splinters}\label{sec:splinters}

Recall that the local rings of a local splinter are normal domains~\cite[Lem.~2.1]{datta_tucker_permanence_splinters}. Hence a connected local splinter is integral and normal, so that its quasi-torsor covers are defined.
For $S$ the spectrum of an algebraically closed field of positive characteristic, and $X$ affine
and $F$-finite, \cref{cor:splinter-trace} below 
is~\cite[Prop.~3.17]{carvajal_rojas_finite_torsors_over_strongly_f_regular_singularities}.

\begin{corollary}\label{cor:splinter-trace}
	Let $X$ be a connected local splinter over~$S$, and let $\pi\colon Y\to X$ be a quasi-torsor
	cover under~$G$. Then the action of $G$ on $Y$ over $S$ is tame.
\end{corollary}
\begin{proof}
	By \cref{prop:tame-pi-splitting}, it suffices that $\pi^{\sharp}$ splits over every affine open
	$U=\Spec A$ of~$X$. Now $A$ is a splinter~\cite[Lem.~2.3]{datta_tucker_permanence_splinters}, since
	its localizations at its maximal ideals are local rings of~$X$. Moreover, $\pi^{-1}(U)\to U$ is finite
	and surjective. Hence $\pi^{\sharp}$ splits over~$U$.
\end{proof}

\subsection{Linearly reductive stabilizers}\label{sec:stabilizers}

 \cref{thm:A} now follows immediately from \cref{thm:B}.
\begin{proof}[Proof of \cref{thm:A}]
	By \cref{cor:splinter-trace}, the action is tame. Hence every stabilizer $G_y$ is linearly reductive by \cref{prop:tame-stabilizers}, and $[Y/G]$ is tame by \cref{thm:B}.
\end{proof}

\section{Local structure of tame stacks}\label{sec:local-structure}
In this section, we fix an algebraically closed field $k$ and a Noetherian henselian local $k$-algebra $R$ with residue
field~$k$.
We start with a general criterion that will be used in the proof of \cref{prop:local-structure}.

\begin{lemma}\label{lem:torsor-criterion}
	Let $S$ be a scheme, let $K$ be a finite locally free $S$-group scheme acting on an
	$S$-scheme~$Z$, and let $f\colon Z\to W$ be a $K$-invariant affine morphism of $S$-schemes
	such that $\cO_W\to(f_*\cO_Z)^K$ is an isomorphism. The
	following are equivalent\,:
	\begin{enumerate}
		\item \label{item:crit-torsor} $f$ is a $K$-torsor\,;
		\item \label{item:crit-free} $K$ acts freely on~$Z$\,;
		\item \label{item:crit-space} $[Z/K]$ is an algebraic space.
	\end{enumerate}
\end{lemma}
\begin{proof}The morphism $q\colon Z\to[Z/K]$ is a $K$-torsor, and $W$ is the
	coarse moduli space of~$[Z/K]$\,; see~\S\ref{sec:quotient-stacks}.
	
	\labelcref{item:crit-free}$\Leftrightarrow$\labelcref{item:crit-space}. The stack $[Z/K]$ is an
	algebraic space if and only if its inertia is
	trivial~\cite[\href{https://stacks.math.columbia.edu/tag/04SZ}{Tag~04SZ}]{stacks-project}. Since the stabilizer group scheme $\{(z,g)\,:\,zg=z\}$ is the
	pullback of the inertia along~$q$ and
	since $q$ is an fppf covering, the inertia is trivial if and only if the stabilizer group
	scheme is trivial, that is, if and only if $K(T)$ acts freely on $Z(T)$ for every
	$S$-scheme~$T$.
	
	\labelcref{item:crit-torsor}$\Rightarrow$\labelcref{item:crit-free}.
	Since $f$ is a $K$-torsor,
	the morphism $Z\times_SK\to Z\times_WZ$, $(z,g)\mapsto(z,zg)$, is an
	isomorphism~\cite[\href{https://stacks.math.columbia.edu/tag/0498}{Tag~0498}]{stacks-project}, and so $K$ acts freely on $Z$.
	
	\labelcref{item:crit-space}$\Rightarrow$\labelcref{item:crit-torsor}.
	An algebraic space is its
	own coarse moduli space. If $[Z/K]$ is an algebraic space, then $[Z/K]\to W$ is therefore an
	isomorphism, and $f$ is a $K$-torsor since $q$ is a $K$-torsor.
\end{proof}

The main step in the proof of \cref{thm:C} is the following consequence of the local structure
theorem of Alper--Hall--Rydh~\cite[Thm.~4.12]{alper_hall_rydh_luna}. The methods of
Abramovich--Olsson--Vistoli~\cite[proof of Prop.~3.6]{abramovich_olsson_vistoli_tame_stacks} would
also establish it, but we
use~\cite[Thm.~4.12]{alper_hall_rydh_luna} for convenience.

\begin{proposition}\label{prop:local-structure}
	Let $G$ be a finite $k$-group scheme acting on an affine $k$-scheme $Y=\Spec S$, and let
	$\pi\colon Y\to X=\Spec R$ be a finite $G$-invariant morphism such that $S^G=R$.
	Assume that the action of $G$ on $Y$ is tame, i.e.\ that $\Tr_{S/R}$ is surjective.
	Let $y$ be a closed point of~$Y$, and let
	$H\coloneqq G_y$. Then $H$ is a linearly reductive closed subgroup scheme of~$G$, and there
	exist a finite $H$-invariant morphism $V=\Spec T\to X$ and an isomorphism
	$[Y/G]\isom[V/H]$ of algebraic stacks over~$X$. Moreover, 
	\begin{enumerate}
\item $T^H=R$\,;
\item for an open subset
$U\subseteq X$, the morphism $V\to X$ is an $H$-torsor over $U$ if and only if $Y\to X$ is a
$G$-torsor over~$U$\,;
\item if $R$ is a normal domain, then the morphism $V\to X$ is a quasi-torsor cover under $H$ if and only if $Y\to X$ is a quasi-torsor cover under $G$.
	\end{enumerate}
\end{proposition}
\begin{proof} In what follows, we use freely the facts laid out in \S \ref{sec:tame-stacks}.
	Let $x$ be the closed point of~$X$. Since $\pi$ is finite, $\pi(y)=x$, and $\kappa(y)$ is a finite
	extension of the algebraically closed field $\kappa(x)=k$. 
	Thus $\kappa(y)=k$, and $H$ is a
	closed subgroup scheme of~$G$. 
	By \cref{thm:B}, $\cM\coloneqq[Y/G]$ is a tame
	stack and $H$ is linearly reductive.
	Moreover, $\cM$ is quasi-compact and
	separated since $Y$ and $Y\times_kG$ are
	affine~\cite[\href{https://stacks.math.columbia.edu/tag/0DUM}{Tag~0DUM}]{stacks-project}, and it is
	locally Noetherian since it is locally of finite type over the Noetherian scheme~$X$.
	Hence $\cM$ is Noetherian. Since $\cM$ is quasi-compact and tame, its coarse moduli space $\rho\colon\cM\to X$ is
	a \emph{good moduli space}, that is, $\rho$ is quasi-compact,
	the functor $\rho_*\colon\Qcoh(\cM)\to\Qcoh(X)$ is exact, and $\cO_X\to\rho_*\cO_{\cM}$ is an
	isomorphism~\cite[Def.~4.1]{alper_good_moduli_spaces}. The diagonal of~$\cM$ over~$k$ is affine\,; indeed, its pullback along the fppf
	covering $Y\times_kY\to\cM\times_k\cM$ is the morphism $Y\times_kG\to Y\times_kY$,
	$(y,g)\mapsto(y,yg)$, of affine
	schemes~\cite[\href{https://stacks.math.columbia.edu/tag/04M9}{Tag~04M9} \&
	\href{https://stacks.math.columbia.edu/tag/04XD}{Tag~04XD}]{stacks-project}. 
	The object $\xi_y\in\cM(k)$ defined by~$y$
	is the image of the closed point~$y$ under the finite morphism~$q$,
	hence a closed point of~$|\cM|$.
	
	The assumptions of~\cite[Thm.~4.12]{alper_hall_rydh_luna}
	are thus met. Since the automorphism group scheme of~$\xi_y$ is $G_y=H$, there exist an
	affine $k$-scheme $\Spec C$ with an action of~$H$ and a cartesian square of algebraic stacks
	\[
	\begin{tikzcd}
	{[\Spec C/H]} \arrow[r] \arrow[d] & \cM \arrow[d, "\rho"] \\
	\Spec C^{H} \arrow[r] & X
	\end{tikzcd}
	\]
	whose bottom arrow is \'etale with $x$ in its image. Let $u\in\Spec C^{H}$ lie over~$x$. Then
	$\kappa(u)=k$ since $k$ is algebraically closed. Since $R$ is
	henselian, the \'etale $R$-algebra $C^{H}$ admits a
	splitting $\tau\colon C^{H}\to R$ such that  $\tau^{-1}(x)=u$\,; see~\cite[\href{https://stacks.math.columbia.edu/tag/04GG}{Tag~04GG}(8)]{stacks-project}.
	Setting $T\coloneqq C\otimes_{C^{H},\tau}R$ and $V\coloneqq\Spec T$, we have
	$[V/H] \isom \cM$ over~$X$.  
	Since the morphism $V\to X$ is the composite of the finite
	morphism $V\to[V/H]\isom\cM$ with~$\rho$, which is proper and
	quasi-finite~\cite[Thm.~1.1(2)]{conrad_keel_mori_via_stacks}, $V$ is finite
	over~$X$~\cite[\href{https://stacks.math.columbia.edu/tag/0A4X}{Tag~0A4X}]{stacks-project}.
	We now prove (i), (ii) and (iii).
	
	Since the coarse moduli spaces of $[V/H]$ and of~$\cM$ are $\Spec T^{H}$ and~$X$, respectively,
	and $[V/H]\isom\cM$ over~$X$, we have $T^{H}=R$, which is~(i).

	For (ii), let $U\subseteq X$ be open, with preimages $\cM_U$, $Y_U$ and~$V_U$ in $\cM$, $Y$
	and~$V$. Since $S^G=R=T^H$ and invariants commute with localization,
	\cref{lem:torsor-criterion} applies over~$\Spec k$ to $Y_U\to U$ and to $V_U\to U$. Hence $Y_U\to U$ is a $G$-torsor if and only if
	$\cM_U=[Y_U/G]$ is an algebraic space, if and only if $[V_U/H]\isom\cM_U$ is an algebraic space,
	if and only if $V_U\to U$ is an $H$-torsor.

Regarding (iii),
the finite morphisms $Y\to X$ and $V\to X$ are torsors over the same open subsets of~$X$ by~(ii), .
	A finite morphism which is a torsor over a big open of~$X$ is surjective, since its image is
	closed and contains a dense open subset. 
	It therefore suffices to show that
	$T$ is a reflexive $R$-module if and only if $S$ is a reflexive $R$-module. 
	Recall that a finite $R$-module is reflexive if and only
	if it is torsion-free and~$S_2$~\cite[\href{https://stacks.math.columbia.edu/tag/0AVB}{Tag~0AVB}]{stacks-project}.
	We compare the
	depths of $T$ and of $S$ through~$Q\coloneqq V\times_{\cM}Y$.
	The projection $Q\to Y$ is the base change of the $H$-torsor $V\to\cM$, and $Q\to V$ is the base
	change of the $G$-torsor $Y\to\cM$. Let $\mathfrak t$, $\mathfrak s$
	and~$\mathfrak{r}$ be the respective images in $\Spec T$, $\Spec S$ and~$\Spec R$ of
	a point  $\mathfrak{q}\in \Spec Q$.
	By~\cite[\href{https://stacks.math.columbia.edu/tag/0337}{Tag~0337}]{stacks-project}, we have
	$\operatorname{depth}T_{\mathfrak t}=\operatorname{depth}\cO(Q)_{\mathfrak q}=\operatorname{depth}S_{\mathfrak s}$.
	The depth of a finite module over $R_{\mathfrak{r}}$ is the minimum of the depths of
	its localizations at the primes
	above~$\mathfrak{r}$~\cite[\href{https://stacks.math.columbia.edu/tag/0AUK}{Tag~0AUK}]{stacks-project}.
	Hence
	$\operatorname{depth}_{R_{\mathfrak{r}}}T_{\mathfrak{r}}=\operatorname{depth}_{R_{\mathfrak{r}}}S_{\mathfrak{r}}$
	for every prime~$\mathfrak r$ of~$R$. Thus $T$ is $S_2$ over~$R$, i.e.\
	$\operatorname{depth}_{R_{\mathfrak{r}}}T_{\mathfrak{r}}\ge\min(2,\dim R_{\mathfrak{r}})$ for
	every~$\mathfrak r$, if and only if $S$ is $S_2$ over $R$. 
	An $S_2$ finite $R$-module is
	torsion-free, since $\dim R_{\mathfrak{r}}\ge1$ for $\mathfrak{r}\neq0$, so that $0$ is its only
	possible associated prime. Therefore $T$ is reflexive if and only if $S$ is reflexive.
\end{proof}

\section{Maximal covers of strongly \texorpdfstring{$F$}{F}-regular germs}\label{sec:extension}

In this section, we fix an algebraically closed field $k$ of characteristic $p>0$ and we prove \cref{thm:C,thm:F-trivial}.\medskip

\subsection{Group actions and the transformation rule for the $F$-signature}
For a finite $k$-group scheme~$G$, we write
$|G|\coloneqq\dim_k\cO(G)$ for its \emph{order}. 
The following lemma relates fixed points to the third hypothesis
of~\cite[Thm.~4.8]{carvajal_rojas_finite_torsors_over_strongly_f_regular_singularities} for the
trace.

\begin{lemma}\label{lem:fixed-trace}
	Let $A\subseteq B$ be a finite extension of local $k$-algebras, with maximal ideals $\fm$
	and~$\mathfrak n$ and residue field~$k$. Let $G$ be a finite $k$-group scheme acting
	on~$\Spec B$ with $B^G=A$. If $G$ fixes the closed point of~$\Spec B$, then
	$\Tr_{B/A}(\mathfrak n)\subseteq\fm$. 
\end{lemma}
\begin{proof} 
	The stabilizer of the closed point $y$ of $\Spec B$ is the fiber over~$y$ of the morphism $G\to\Spec B$, $g\mapsto yg$, and $G$ fixes~$y$ if and only if
	$a^{\sharp}(\mathfrak n)\subseteq\mathfrak n\otimes_k\cO(G)$. 
	Thus
	$\Tr_{B/A}(\mathfrak n)=(\id_B\otimes\Tr_G)\bigl(a^{\sharp}(\mathfrak n)\bigr)$ lies in
	$\mathfrak n\cap A=\fm$. 
\end{proof}

We say that a ring~$A$ satisfies~\eqref{eq:star} if
\begin{equation}\label{eq:star} \tag{$\dagger$}
\parbox{0.85\textwidth}{$A$ is an $F$-finite strongly $F$-regular Noetherian strictly henselian
	local $k$-algebra which is a domain of dimension at least two with residue field~$k$.}
\end{equation}
Recall that a scheme is said to be \emph{$F$-finite} if its absolute Frobenius $F$ is a finite morphism.
A ring satisfying \eqref{eq:star} is excellent since it is
$F$-finite~\cite[Cor.~2.6]{kunz_noetherian_rings_char_p}. Moreover, a strongly $F$-regular ring~$A$ is a
splinter~\cite[Thms.~7.11 \&~9.2]{hochster_tight_closure_strongly_f_regular}\,; in particular, $A$ is a normal
domain~\cite[Lem.~2.1]{datta_tucker_permanence_splinters} and
its $F$-signature
$s(A)\in[0,1]$ is
positive~\cite[\S2.1]{carvajal_rojas_finite_torsors_over_strongly_f_regular_singularities}.

\begin{proposition}\label{prop:fixed-step}
	Let $A$ satisfy~\eqref{eq:star}, let $A\subseteq B$ be a finite extension of local rings, and let $G$ be a
	finite $k$-group scheme. Assume that $\Spec B\to\Spec A$ is a quasi-torsor
	cover under~$G$ and that $G$ fixes the closed point of~$\Spec B$. Then $B$ satisfies~\eqref{eq:star}, and
	$s(B)=|G|\,s(A)$.
\end{proposition}
\begin{proof}
	Let $\mathfrak n$ and $\fm$ be the maximal ideals of $B$ and~$A$. Since $B$ is finite
	over~$A$, it is Noetherian, $F$-finite and henselian.
	By \cref{lem:trace-generates}, the trace
	$\Tr_{B/A}$ freely generates $\Hom_A(B,A)$ as a $B$-module. It is surjective by \cref{cor:splinter-trace}, since $\Spec A$
	is a connected local splinter by~\eqref{eq:star}. Moreover, $B^G=A$, so that $\Tr_{B/A}(\mathfrak n)\subseteq\fm$ by \cref{lem:fixed-trace}.
	The generic fiber of $\Spec B\to\Spec A$ is a $G$-torsor, so that $\dim_KB\otimes_AK=|G|$ for
	the fraction field~$K$ of~$A$. Hence the transformation
	rule~\cite[Thm.~4.8]{carvajal_rojas_finite_torsors_over_strongly_f_regular_singularities} gives
	$s(B)=|G|\,s(A)$, and shows that $B$ is a strongly $F$-regular domain.
\end{proof}

\subsection{Maximal covers and the proof of \cref{thm:C}}
From now on, $R$ satisfies~\eqref{eq:star}.

\begin{definition}[Maximal cover]\label{def:maximal-cover-variant}
	A \emph{maximal cover} of~$R$ is a finite chain
	$$R=R_0\subsetneq R_1\subsetneq\dots\subsetneq R_t=R^{\star},\quad t\ge0,$$
	of finite local extensions of local rings with the following properties\,:
	\begin{enumerate}
\item \label{item:i} each
$\Spec R_i\to\Spec R_{i-1}$ is a quasi-torsor cover under a finite $k$-group
scheme~$G_i$ which fixes the closed point of~$\Spec R_i$\,;
\item every torsor over a big open of $X^{\star}\coloneqq\Spec R^{\star}$ under a
 finite $k$-group scheme extends to~$X^{\star}$.
	\end{enumerate}
\end{definition}

\begin{lemma}\label{lem:one-step}
	Let $A$ satisfy~\eqref{eq:star}, and let $G$ be a finite $k$-group scheme of minimal order such that some
	$G$-torsor over a big open of $\Spec A$ does not extend to~$\Spec A$. 
	Then 
	\begin{enumerate}
\item $G$ is nontrivial
and linearly reductive\,;
\item there is a finite extension of local rings $A\subsetneq B$
such that $\Spec B\to\Spec A$ is a quasi-torsor cover under~$G$ which fixes the closed point
of~$\Spec B$.
	\end{enumerate}
\end{lemma}
\begin{proof}
	Let $X\coloneqq\Spec A$, with closed point~$x$, and let $V_0\to U$ be a $G$-torsor over a big
	open $U\subseteq X$ that does not extend to a $G$-torsor over~$X$. 
	Then $G$ is nontrivial, since a torsor under
	the trivial group is an isomorphism. 
	By \cite[Prop.~3.7 \& Lem.~3.4]{vial_fundamental_group_schemes_gFr}, $V_0$ extends uniquely to a quasi-torsor cover $\pi\colon Y=\Spec B\to X$ under~$G$, and we have $B^G=A$ by \cite[Rmk.~3.6]{vial_fundamental_group_schemes_gFr}. 
	The cover $\pi$ is not a $G$-torsor, since $V_0$ does not extend.
	Since $X$ is a splinter, the action of $G$ on $Y$ is tame by \cref{cor:splinter-trace}. Let $y$ be a closed point of~$Y$. 
	By \cref{prop:local-structure}, $H\coloneqq G_y$ is a linearly reductive closed
	subgroup scheme of~$G$, and there is a finite $H$-invariant morphism $V\to X$ which is a quasi-torsor cover under~$H$, but not a torsor under $H$.
	By the minimality of~$|G|$, we have $|H|\ge|G|$. 
	Since $H$ is a closed subgroup scheme of~$G$, it follows
	that $H=G$. In particular, $G$ is linearly reductive and fixes~$y$.

Finally, since $\rho\colon[Y/G]\to X$ is a coarse moduli space and since $x$ is the only $k$-point of $X$, $Y(k)$ is a single $G(k)$-orbit, and we get $Y(k) = \{y\}$ since $G$ fixes~$y$. Hence, $A\subsetneq B$ is an extension of local rings.
\end{proof}

We are now in a position to establish the following slightly more precise version of \cref{thm:C}.

\begin{theorem}\label{thm:CR-main}
	The ring $R$ has a maximal cover $R=R_0\subsetneq R_1\subsetneq\dots\subsetneq R_t=R^{\star}$
	in the sense of \cref{def:maximal-cover-variant}. Moreover, every such maximal cover has the following
	properties\,:
	\begin{enumerate}[label=\textup{(\arabic*)}]
		\item each $R_i$ satisfies~\eqref{eq:star}\,;
		\item each $G_i$ is nontrivial and linearly reductive\,;
		\item $|G_1|\cdots|G_t|\le1/s(R)$\,; in particular $t\le\log_2(1/s(R))$.
	\end{enumerate}
\end{theorem}
\begin{proof}
	Properties~(1), (2) and~(3) hold for any chain of finite local extensions of local
	rings satisfying \ref{item:i} of \cref{def:maximal-cover-variant}. 
	Indeed, by \cref{prop:fixed-step} and induction on~$i$, each $R_i$ satisfies~\eqref{eq:star}, and
	$s(R_t)=|G_1|\cdots|G_t|\,s(R)$. The latter yields
	$|G_1|\cdots|G_t|=s(R_t)/s(R)\le1/s(R)$.
	Since $G_i$
	is the stabilizer of the closed point of~$\Spec R_i$ and $\Spec R_{i-1}$ is a connected local
	splinter by~\eqref{eq:star},
	\cref{thm:A} shows that $G_i$ is linearly reductive.
	Moreover,  each $G_i$ is nontrivial\,; otherwise $R_i$ would be a finite birational extension of the normal
	domain~$R_{i-1}$, hence equal to~$R_{i-1}$.

	It remains to construct a maximal cover.
	Set $R_0\coloneqq R$. Let $i\ge1$, and assume that $R_{i-1}$ is constructed and
	satisfies~\eqref{eq:star}. If every torsor over a big open of $\Spec R_{i-1}$ under a finite
	$k$-group scheme extends, we stop and set $R^{\star}\coloneqq R_{i-1}$. Otherwise, let $G_i$ be a
	finite $k$-group scheme of minimal order such that some $G_i$-torsor over a big open of
	$\Spec R_{i-1}$ does not extend. Then \cref{lem:one-step} provides a finite extension of local rings
	$R_{i-1}\subsetneq R_i$ such that $\Spec R_i\to\Spec R_{i-1}$ is a quasi-torsor cover under~$G_i$
	and $G_i$ fixes the closed point of~$\Spec R_i$. Moreover, $R_i$ satisfies~\eqref{eq:star}
	by \cref{prop:fixed-step}. Since
	$i\le\log_2(1/s(R))$, the construction stops after at most $\log_2(1/s(R))$ steps. Its result is a maximal cover in the sense of
	\cref{def:maximal-cover-variant}.
\end{proof}

\begin{remark}
	A maximal cover in the sense of \cref{def:maximal-cover-variant} is a maximal cover in the sense of
Carvajal-Rojas~\cite[Thm.~4.25]{carvajal_rojas_finite_torsors_over_strongly_f_regular_singularities}.
Moreover, if $R=R_0\subsetneq\dots\subsetneq R_t=R^{\star}$ is a chain as
in~\cite[Thm.~4.25]{carvajal_rojas_finite_torsors_over_strongly_f_regular_singularities}, then
 $R^{\star}$ satisfies~\eqref{eq:star} and
every torsor over a big open of~$\Spec R^{\star}$ under a finite $k$-group scheme
extends to~$\Spec R^{\star}$.
Let indeed $G$ be a finite $k$-group scheme of minimal order such that some $G$-torsor over a
big open of~$\Spec R^{\star}$ does not extend.
Then $G$ is linearly reductive by \cref{lem:one-step}, hence $G$ has neutral component of multiplicative type, in particular solvable.
This contradicts~\cite[Thm.~4.25(3)]{carvajal_rojas_finite_torsors_over_strongly_f_regular_singularities}.
\end{remark}

\subsection{$F$-trivial vector bundles on big opens of a maximal cover are trivial}
Finally, we prove \cref{thm:F-trivial}.
Let $n,e\ge1$. The kernel $(\mathrm{GL}_n)_e$ of the relative Frobenius homomorphism
$\phi_e\colon\mathrm{GL}_n\to\mathrm{GL}_n$ which raises the matrix entries to the $p^{e}$-th
power  is a finite $k$-group scheme called the \emph{Frobenius kernel}.
For a $k$-scheme $Z$, the exact sequence
$1\to(\mathrm{GL}_n)_e\to\mathrm{GL}_n\xrightarrow{\phi_e}\mathrm{GL}_n\to1$ of fppf sheaves
gives
an exact sequence of pointed sets
\[
{\mathrm H}^{1}_{\mathrm{fppf}}(Z,(\mathrm{GL}_n)_e)\longrightarrow
{\mathrm H}^{1}(Z,\mathrm{GL}_n)\xrightarrow{\ \phi_{e*}\ }
{\mathrm H}^{1}(Z,\mathrm{GL}_n).
\]
The map $\phi_{e*}$ raises the
entries of a cocycle to the $p^{e}$-th power, so that it sends the class of a vector bundle $\mcE$ to that of
$(F^{e})^{*}\mcE$. Hence, if  $\mcE$ satisfies
$(F^{e})^{*}\mcE\isom\cO_Z^{\oplus n}$, then it is attached to the $\mathrm{GL}_n$-torsor
$P\times^{(\mathrm{GL}_n)_e}\mathrm{GL}_n$ for some $(\mathrm{GL}_n)_e$-torsor $P\to Z$. Here the
\emph{contracted product} $P\times^{(\mathrm{GL}_n)_e}\mathrm{GL}_n$ is the quotient of
$P\times_k\mathrm{GL}_n$ by the right action $(v,h)\cdot g\coloneqq(vg,g^{-1}h)$
of~$(\mathrm{GL}_n)_e$. It is a $\mathrm{GL}_n$-torsor over~$Z$ for the action of
$\mathrm{GL}_n$ by right multiplication on the second
factor~\cite[III, \S4, 3.1--3.2]{demazure_gabriel_groupes_algebriques}.

\begin{proof}[Proof of \cref{thm:F-trivial}]
	Let $U^{\star}\subseteq X^{\star}$ be a big open subset, and let $\mcE$ be an $F$-trivial vector
	bundle of rank $n$ on $U^{\star}$, with $(F^{e})^{*}\mcE\isom\cO_{U^{\star}}^{\oplus n}$. We may assume that $n,e\ge1$ since $\mcE$ is
	trivial if $n=0$ or $e=0$. By the above, $\mcE$ is attached to the
	$\mathrm{GL}_n$-torsor $P\times^{(\mathrm{GL}_n)_e}\mathrm{GL}_n$ for some
	$(\mathrm{GL}_n)_e$-torsor $P\to U^{\star}$. The torsor $P$ extends to a
	$(\mathrm{GL}_n)_e$-torsor $\bar P\to X^{\star}$, by \cref{def:maximal-cover-variant}. The vector bundle attached to
	$\bar P\times^{(\mathrm{GL}_n)_e}\mathrm{GL}_n$ is free since $X^{\star}$ is local, and it restricts
	to~$\mcE$. So $\mcE$ is trivial.
\end{proof}

\printbibliography
\end{document}